\documentclass[a4paper,12pt]{amsart}
\usepackage{amsmath,amssymb,amsthm}
\usepackage{indentfirst}
\usepackage[expansion=false]{microtype}
\usepackage[hidelinks]{hyperref}

\allowdisplaybreaks
\theoremstyle{plain}
\newtheorem{theorem}{Theorem}

\newtheorem{proposition}{Proposition}[section]
\newtheorem{lemma}{Lemma}[section]
\newtheorem{remark}{Remark}[section]
\numberwithin{equation}{section}

\newcommand{\Z}{\mathbb Z}
\newcommand{\Q}{\mathbb Q}
\newcommand{\C}{\mathbb C}
\newcommand{\R}{\mathbb R}
\newcommand{\F}{\mathbb F}
\newcommand{\Sp}{\mathrm{Sp}}
\newcommand{\Sph}{\mathbb S}
\newcommand{\HH}{\mathbb H}
\newcommand{\Sec}{\operatorname{Sec}}
\newcommand{\fib}{\operatorname{fib}}
\newcommand{\hofib}{\operatorname{hofib}}
\newcommand{\id}{\mathrm{id}}
\newcommand{\GL}{\mathrm{GL}}
\newcommand{\Map}{\operatorname{Map}}
\newcommand{\Hom}{\operatorname{Hom}}
\newcommand{\wt}{\operatorname{wt}}
\newcommand{\A}{\mathcal A}
\newcommand{\LL}{\mathcal L}
\newcommand{\M}{\mathcal M}
\newcommand{\G}{\mathcal G}
\newcommand{\T}{\mathcal T}
\newcommand{\htQ}{\Sph_{\Q}}
\newcommand{\germ}{\Gamma_n^{\C}}
\newcommand{\sym}{\mathfrak S_n}

\hypersetup{pdftitle={The Gromov-Landweber-Adachi problem concerning complex structures on open manifolds}}
\title[Complex structures on open manifolds]{\textbf{The Gromov-Landweber-Adachi problem concerning complex structures on~open~manifolds}}
\author[Chao Qian]{Chao Qian}\address{School of Mathematics and Statistics, Beijing Institute of Technology, Beijing
100081, P.R. China}
\email{6120150035@bit.edu.cn}
\author[Z. Z. Tang]{Zizhou Tang}\address{Chern Institute of Mathematics $\&$ LPMC, Nankai University, Tianjin 300071, P. R. China}
\email{zztang@nankai.edu.cn}
\thanks {The project is partially supported by the NSFC (No. 12371048, 12526205), and Nankai Zhide Foundation. 
}

\date{}
\begin{document}
\begin{abstract}
A fundamental problem in complex geometry is to determine if a given almost complex structure on an open manifold is homotopic to a complex one. Since 1973, M. Gromov, P. S. Landwenber and M. Adachi made important contributions. They solved the problem for dimensions $4$ and $6$. Very recently, the problem for dimension $8$ was solved. The present paper completely solves the problem for arbitrary dimensions. That is, we show that every almost complex structure on an open manifold is homotopic to a complex one.
\end{abstract}
\maketitle

\section{\textup{\textbf{Introduction}}}\label{sec:intro}

Let $M$ be a smooth manifold of real dimension $2n$, $n\geq 1$.
An \emph{almost complex structure} on $M$ is a smooth bundle
endomorphism $J\colon TM\to TM$ satisfying
\[
                         J^2=-\id_{TM}.
\]
Write $(TM,J)$ for the complex vector bundle of rank $n$ with
$\sqrt{-1}$ acting by $J$. We call $J$ \emph{integrable} if it
is induced by a complex atlas. Denote by $\mathcal J(M)$ the space
of almost complex structures on $M$ and by $\mathcal I(M)$ its
subspace of integrable structures.

All manifolds are Hausdorff, second countable and without boundary.
A manifold is called \emph{open} if it has no compact components.

A fundamental problem in complex geometry, dating back to the 1970s, asks whether
every open almost complex manifold admits a complex structure.
More strongly, one may ask whether every almost complex structure
on an open manifold is homotopic through almost complex structures
to an integrable one. By the end
of the 1970s, the work of M.~Gromov \cite{Gro73}, P.~S.~Landweber \cite{Landweber} and
M.~Adachi \cite{Adachi,Adachi2} had given an affirmative answer
in real dimensions at most six. Very recently, F.~Samuelsen
\cite[Theorems~1.2 and~1.5]{Sam} settled the eight-dimensional
case by establishing a surjectivity theorem in integral homology.

Our main result is the following theorem which provides a complete answer to the fundamental problem.

\begin{theorem}\label{main}
Let $M$ be an open smooth manifold of real dimension $2n$.
Every almost complex structure on $M$ is homotopic through almost
complex structures to an integrable one.
\end{theorem}

Based on the framework developed by Haefliger \cite{Haefliger},
the above problem can be reformulated as a lifting problem
in homotopy theory. We shall deduce Theorem~\ref{main}
from the following lifting theorem.

Let $\germ$ be the topological groupoid with object space $\C^n$
and arrows the germs of local biholomorphisms, with the sheaf topology.
Write $B_r=B\GL(r,\C)$ for $r\ge 1$. Differentiation at the source
gives
\[
  p:E=B\germ\longrightarrow B_n\simeq BU(n).
\]
We take the Schubert CW structure on $BU(n)$ and write $B_n^{(k)}$
for its $k$-skeleton, with the map to $B_n$ given by the unitary
inclusion. For a holomorphic Haefliger structure classified by
$u\colon X\to E$, the composite $p u$ classifies its normal bundle.

\begin{theorem}\label{lift}
For every $n\ge 1$ the inclusion $B_n^{(2n-2)}\to B_n$ lifts up to
homotopy through $p$. Equivalently, every complex vector bundle of rank
$n$ over a CW complex of dimension at most $2n-1$ is the normal
bundle of a holomorphic Haefliger structure of complex codimension $n$.
\end{theorem}

The equivalence follows by cellular approximation, since the Schubert
cells of $BU(n)$ all have even dimension. For the reverse implication, take the restriction
of the universal bundle to the indicated skeleton.

\begin{proof}[Proof of Theorem~\ref{main} assuming Theorem~\ref{lift}]
By Phillips \cite{Phillips67}, $M$ admits a handle
decomposition without handles of index $2n$. Thus $M$ has the
homotopy type of a CW complex of dimension at most $2n-1$.
Applying Theorem~\ref{lift} to $(TM,J)$ gives a lift of its
classifying map through $p$.

We recall how the lifting criterion of Haefliger
\cite{Haefliger,Landweber} applies here. The graph construction for
the resulting germ cocycle gives a neighborhood $Y$ of a section
$s\colon M\to Y$ in a bundle of real fiber dimension $2n$.
It carries a transversely holomorphic foliation $\mathcal F$ of
complex codimension $n$ and a complex bundle isomorphism
\[
              \Phi_0\colon (TM,J)\longrightarrow s^*\nu\mathcal F,
              \qquad \nu\mathcal F=TY/T\mathcal F.
\]
Indeed, in local product charts the changes in the transverse variable
are represented locally by fixed biholomorphisms. Thus $Y$ and
$\mathcal F$ are smooth even if the original section is only continuous.
We may approximate $s$ by a smooth section in $Y$, transport the
normal identification along this homotopy and smooth it in the bundle
of complex isomorphisms.

Write $q\colon TY\to\nu\mathcal F$ for the quotient map.
By Phillips' transversality theorem \cite[Theorem~2]{Phillips70},
the formal normal epimorphism $(s,\Phi_0)$ can be joined through
normal epimorphisms $(f_t,\Phi_t)$ to $(f_1,q\circ df_1)$, where
$f_1$ is transverse to $\mathcal F$. The relevant open,
diffeomorphism-invariant relation in Gromov's $h$-principle
\cite[Chapter~2]{Gromov} is transversality of maps to this fixed
foliation. Each $\Phi_t$ is a real isomorphism since both ranks
are $2n$. If $J_\nu$ denotes the transverse complex structure, then
\[
               J_t=\Phi_t^{-1}(f_t^*J_\nu)\Phi_t,\qquad J_0=J .
\]
At $t=1$ the transverse coordinates pull back to local diffeomorphisms
with holomorphic transition maps. Hence $J_1$ is integrable.
Taking the path constant near its ends, we may smooth it relative
to the ends as a section of the bundle of linear complex structures.
\end{proof}

\subsection*{The lifting problem}
Write $F=\hofib(p)$. The connectivity input we use is Landweber's
theorem \cite{Landweber}
\begin{equation}\label{land}
                 \pi_j F=0\qquad (0\le j<n).
\end{equation}
Here the assertion in degree zero means path connectedness.
Adachi \cite{Adachi} also proved vanishing in degree $n$.
We shall only need \eqref{land}.
The holomorphic Haefliger--Thurston conjecture
\cite[Conjecture~1.3]{Sam} predicts vanishing
through degree $2n$. Our argument concerns the existence of a section
on a skeleton. It does not establish the predicted connectivity of
the fiber.

Set $d=2n-2$. In higher dimensions successive obstructions to a
section can depend on the choices of earlier partial sections. We use
\eqref{land} and the Freudenthal theorem to express the entire problem
through dimension $d$ by one class with coefficients in a local
system of spectra. We use a truncation of the stable cohomotopy
Euler class of Klein and Williams
\cite[Definition~3.4 and Corollary~3.5]{KW}.
We construct the class over $B_{2n}$ by first
adding a trivial summand of rank $n$ to the derivative. This choice
of rank will also occur in the geometric construction.

There are two distinct uses of a torus in the proof. Write
$T_m=(S^1)^m$ and let $D_m=(\Q/\Z)^m$ be the discrete group of
tuples of roots of unity. In the first step we prescribe linear germs on
$D_n\rtimes\sym$ inside the normalizer $T_n\rtimes\sym$.
Milnor \cite[Sections~2--3]{Milnor} used the normalizer and
the Becker--Gottlieb transfer \cite{BG} to compare the homology of
Lie groups with that of their discrete counterparts. In the proof of
\cite[Theorem~4.4]{Sam}, Samuelsen considered a relative lifting
problem for the discrete linear group under a finiteness assumption
on the homotopy groups of $F$. The proofs of Theorems~\ref{main}
and~\ref{lift} require no such finiteness assumption and use no
result of \cite{Sam}.
For the pair formed by the normalizer and its indicated discrete
subgroup, the relative section spectrum of our bounded system is
rational, even for arbitrary abelian groups in its Postnikov layers.
The resulting class $\omega$ over $B_{2n}$
still detects the integral obstruction by transfer.

In the second step the complexification of $T_n$ acts holomorphically on
an open subset of $\C^{2n}$. Its transverse germs give a class
$\eta$ over $BT_{2n}$. On each coordinate $n$-torus the action
of the torsion subgroup has a fixed point with linear transverse
germs. This identifies the restrictions of $\eta$ and the pullback
of $\omega$. A calculation with the coinvariant algebra shows that
these restrictions jointly detect the class precisely in the range
we need. On the acting $n$-torus itself the prescribed trivialization
extends, so that $\eta$ restricts to zero. The weights of the action
are chosen so that this last restriction detects classes from $B_{2n}$.

\section{A single obstruction in the stable range}\label{sec:stable}

We assume $n\ge3$ until the proof of Theorem~\ref{lift}. Write
\[
 B=B_{2n},\qquad i:B_n\longrightarrow B,\qquad \bar p=i p ,
\]
where $i$ is induced by $A\mapsto A\oplus I_n$. All statements
about spaces, fibers and sections are homotopy invariant.
We work in compactly generated spaces and use CW approximations and
fibration replacements as needed. Unless otherwise indicated, a
classifying space is the ordinary geometric realization of the nerve.
We justify this choice for $\germ$ in Section~\ref{sec:geometry}.

\subsection{Coefficients}
A local system of spectra on $X$ is a functor from the fundamental
$\infty$-groupoid of $X$ to spectra \cite{ABG,MS}. For such a
system $\M$ and a map $l:Y\to X$, put
\begin{align*}
 \Sec(X;\M)&=\lim_X \M,\qquad
 \HH^a(X;\M)=\pi_{-a}\Sec(X;\M),\\
 \Sec(X,Y;\M)&=\fib\big(\Sec(X;\M)\longrightarrow\Sec(Y;l^*\M)\big).
\end{align*}
All limits are homotopy limits. Relative groups have the same grading.
Write $\Sph$ for the constant sphere spectrum. A degree-one cocycle
is a map $\Sph\to\Sigma\M$, or equivalently a point of
$\Omega^\infty\Sec(X;\Sigma\M)$. A relative cocycle consists of a
cocycle on $X$ and a path from its restriction on $Y$ to zero.
By a homotopy between nullhomotopies we shall always mean one
fixing both endpoints.

We say that a system has degrees in $[a,b]$ if its fiber homotopy
groups vanish outside this interval. The Postnikov filtration of a
bounded system pulled back from a simply connected space has constant
layers $\Sigma^t HV_t$, where $V_t$ is the homotopy group in degree
$t$. Indeed the automorphism space of an Eilenberg--MacLane spectrum
is discrete up to homotopy. The extensions between the layers may be
nonconstant. In particular,
\begin{equation}\label{layer}
 \pi_k\Sec(X;\Sigma^t HV)=H^{t-k}(X;V).
\end{equation}

\begin{lemma}\label{compare}
Let $\Phi\to\Psi$ be a natural transformation of exact functors from
local systems of spectra (or of rational spectra) to spectra.
If it induces isomorphisms on
$\pi_k$ for $k\ge-2$ on each Postnikov layer of a bounded system
$\M$, then it induces isomorphisms on $\pi_k$ for $k\ge-1$
on $\M$.
\end{lemma}

\begin{proof}
Write $\mathcal D$ for the pointwise cofiber of the transformation.
This is again an exact functor. On each layer
its homotopy groups vanish in degrees $k\ge-1$, by the exact
sequence. This vanishing is preserved by finite extensions. In the exact sequence
\[
 \pi_{k+1}\mathcal D(\M)\longrightarrow \pi_k\Phi(\M)
 \longrightarrow \pi_k\Psi(\M)\longrightarrow \pi_k\mathcal D(\M)
\]
the outer groups therefore vanish for $k\geq -1$.
\end{proof}

Both absolute and relative section spectra are exact functors, since
limits preserve fiber sequences. For systems with upper degree $d-1$,
\eqref{layer} and Lemma~\ref{compare} require ordinary comparisons only
through degree $d+1=2n-1$. There is no finiteness requirement on the
ranks of the coefficient groups or on the dimension of the spaces.

\subsection{The augmentation}
For a map $g:X\to B$, a lift through $\bar p$ will mean a map
$h:X\to E$ together with a specified homotopy $\bar p h\simeq g$.

\begin{proposition}\label{stable}
There is a local system $\A$ on $B$ in degrees $[n,d-1]$
and a cocycle $\delta:\Sph\to\Sigma\A$ with the following properties.
\begin{enumerate}
\item A lift of $g$ through $\bar p$ gives a nullhomotopy of
$g^*\delta$, naturally under pullback and homotopy of lifts.
\item If $i^*[\delta]=0$ in $\HH^1(B_n;i^*\A)$, then the
inclusion $B_n^{(d)}\to B_n$ lifts through $p$.
\end{enumerate}
\end{proposition}

\begin{proof}
The homotopy fiber of $B_r\to B_{r+1}$ is $S^{2r+1}$, as one sees
using unitary groups. Thus $i$ is $(2n+1)$-connected. The fiber
sequence
\[
 F\longrightarrow \bar F=\hofib(\bar p)\longrightarrow\hofib(i)
\]
shows that $F\to\bar F$ is $2n$-connected. In particular $\bar F$
is $(n-1)$-connected by \eqref{land}.

Regard $\bar p$ as a family of spaces over $B$. Adjoin a disjoint
basepoint and form the suspension spectrum in each fiber. Let
$\mathcal R$ be the fiber of the augmentation in the resulting sequence
\begin{equation}\label{aug}
 \mathcal R\longrightarrow\Sigma^\infty_{B,+} E
    \xrightarrow{\epsilon}\Sph\xrightarrow{\partial}\Sigma\mathcal R .
\end{equation}
The cofiber of $\epsilon$ is the suspension spectrum of the
fiberwise unreduced suspension, based at one pole. The map $\partial$
is induced by the other pole, as in \cite[Section~3]{KW}.
A point $x_0$ in a single fiber splits the augmentation there.
The fiber of $\mathcal R$ there is the reduced suspension spectrum
of $(\bar F,x_0)$. Hence $\mathcal R$ is $n$-connective.
Define
\[
 \A=\tau_{\le d-1}\mathcal R,\qquad
 \delta:\Sph\xrightarrow{\partial}\Sigma\mathcal R
                    \longrightarrow\Sigma\A.
\]

Let $\T\to B$ be the fiberwise space of paths from the section of
$\Omega^\infty\Sigma\A$ represented by $\delta$ to the zero section.
The homotopy fiber of $\partial$ in \eqref{aug} is
$\Sigma^\infty_{B,+}E$. A point of $E$ lifts the unit of $\Sph$
under $\epsilon$, hence specifies such a path after truncation. This
gives a map $E\to\T$ over $B$. Transport of its paths along the
specified homotopy in a lift proves the first assertion.

For the second, first work in one fiber. Translating by the path
of $x_0$ identifies the map on that fiber with
\[
 \bar F\longrightarrow\Omega^\infty\Sigma^\infty(\bar F,x_0)
 \longrightarrow\Omega^\infty\tau_{\le d-1}
                          \Sigma^\infty(\bar F,x_0).
\]
Indeed, in the splitting of the augmentation the difference of the
two unit lifts is represented by $[x]-[x_0]$. The first arrow is
$(2n-1)$-connected by Freudenthal. The composite is $d$-connected,
since the truncation retains all homotopy groups below $d$ and
its target has zero $\pi_d$.

The choice of $x_0$ is used only to compute connectivity on one
fiber at a time. There is a canonical map from $E$ over $B_n$ to the homotopy
pullback $i^*(E\xrightarrow{\bar p}B)$. Its fiber map is
$F\to\bar F$. Consequently the induced map
\[
             (E\xrightarrow{p}B_n)\longrightarrow i^*\T
\]
over $B_n$ is $d$-connected on fibers. A nullhomotopy of $i^*\delta$
is a section of $i^*\T$. Over $B_n^{(d)}$ the section lifts through
the displayed map by cellular obstruction theory, since the homotopy
fibers are $(d-1)$-connected. This gives the asserted lift through $p$.
\end{proof}

\section{A relative obstruction with integral coefficients}\label{sec:relative}

The cocycle $\delta$ will be used with a specified nullhomotopy on
a subgroup given the discrete topology. We first explain why the resulting relative
class can be computed using rational coefficients.

\subsection{The coefficient comparison}
Write $\htQ$ for the rational sphere and let
\[
 \LL=\Hom_{\Sp}(\htQ,\A),\qquad e:\LL\longrightarrow\A
\]
be the fiberwise function spectrum and evaluation along
$\Sph\to\htQ$. Multiplication by any positive integer on $\LL$
is an equivalence, as it can be computed on the source $\htQ$.
Thus $\LL$ is rational. It has degrees in $[n-1,d-1]$.
Indeed $\htQ$ is the telescope
$\Sph\xrightarrow{2}\Sph\xrightarrow{3}\Sph\xrightarrow{4}\cdots$.
On applying the function spectrum functor in the first variable, the
Milnor exact sequence for the inverse tower can lower the bottom
degree by at most one.

\begin{lemma}\label{relative}
Suppose $Y\xrightarrow{l}X\xrightarrow{g}B$ are maps of connected
spaces. Assume that $l$ is a homology equivalence over $\F_p$
for every prime $p$ and that $\widetilde H_*(Y;\Q)=0$.
Then both maps in
\begin{equation}\label{reliso}
 \HH^1(X,Y;g^*\A)
 \ \xleftarrow{\ e_*\ }\ \HH^1(X,Y;g^*\LL)
 \ \longrightarrow\ \HH^1(X;g^*\LL)
\end{equation}
are natural isomorphisms.
\end{lemma}

\begin{proof}
Put $R=\Sec(X,Y;g^*\A)$ and denote by $/p$ the cofiber of
multiplication by $p$. Exactness gives
\[
           R/p\simeq\Sec(X,Y;g^*(\A/p)).
\]
The system $\A/p$ is bounded, and its homotopy groups fit into
short exact sequences
\[
 0\longrightarrow(\pi_t\A)/p\longrightarrow\pi_t(\A/p)
       \longrightarrow(\pi_{t-1}\A)[p]\longrightarrow0 .
\]
The outer terms are vector spaces over $\F_p$. The coefficient
groups are constant since they come from the simply connected space
$B$. Relative ordinary cohomology with coefficients in either outer
term vanishes in every degree by the mod-$p$ hypothesis. The same
holds for the middle term, and induction on the Postnikov layers
gives $R/p\simeq0$.

It follows that every positive integer acts invertibly on $R$.
The function spectrum out of $\htQ$ commutes with limits, so the
relative section spectrum for $g^*\LL$ is
\[
 \Hom_{\Sp}(\htQ,R)\simeq
 \lim\big(R\xleftarrow{2}R\xleftarrow{3}R\xleftarrow{4}\cdots\big).
\]
Evaluation is projection to the first term of a tower of equivalences.
This proves the left isomorphism in \eqref{reliso}. For the right
one, $\HH^a(Y;l^*g^*\LL)=0$ for $a=0,1$, since each layer
contributes ordinary rational cohomology in degree $t+a>0$, with
$t\ge n-1$. Apply the relative exact sequence.
\end{proof}

For a nullhomotopy $s$ of $l^*g^*\delta$, let
\begin{equation}\label{odef}
       o(g,s)\in\HH^1(X;g^*\LL)
\end{equation}
correspond under \eqref{reliso} to $(g^*\delta,s)$. It depends only
on the homotopy class of $s$ relative to its endpoints. We will use
the implications
\begin{equation}\label{implications}
 \text{$s$ extends up to homotopy}
 \ \Longrightarrow\ o(g,s)=0
 \ \Longrightarrow\ g^*[\delta]=0.
\end{equation}
Indeed an extension, together with the homotopy to the prescribed
boundary path, gives a nullhomotopy in the homotopy fiber of
restriction. Forgetting the boundary data in \eqref{reliso} gives
the identity
\[
                    e_*o(g,s)=g^*[\delta].
\]
In particular, the original class is recovered by evaluation.
For a map of pairs
the construction commutes with pullback. If the two maps to $B$
agree by a specified homotopy, applying the construction on the
cylinder pair transports both the coefficients and $s$ along that
homotopy.

\subsection{Tori and their normalizers}
Use the homomorphism $\Q/\Z\to S^1$, $t\mapsto\exp(2\pi\sqrt{-1}\,t)$,
in each coordinate of $D_m\to T_m$. Put
\[
 N=T_n\rtimes\sym\subset U(n),\qquad N_0=D_n\rtimes\sym,
 \qquad j:BN\longrightarrow B_n,\qquad b=i j .
\]
We give $D_m$ and $N_0$ the discrete topology. Their maps to
$T_m$ and $N$ are continuous injections with dense image.

\begin{lemma}\label{pairs}
The pairs $(BT_m,BD_m)$ and $(BN,BN_0)$ satisfy the hypotheses
of Lemma~\ref{relative} concerning $Y\to X$.
\end{lemma}

\begin{proof}
The homotopy fiber of $BD_1\to BT_1$ is $B\Q$, with $\Q$
discrete. Indeed the pullback of the universal circle bundle is
$ED_1\times_{D_1}S^1$, which is the quotient of the contractible
space $ED_1\times\R$ by
\[
           (e,t)\cdot q=(e\cdot[q],t-q),\qquad q\in\Q .
\]
This is a covering action, as can be seen using an evenly covered
set in $BD_1$ and an interval of length less than one in $\R$.
The positive-degree mod-$p$ homology of $B\Q$ vanishes. In the
filtered union of the groups $(1/k!)\Z$, the maps on first homology
are multiplication by $k+1$, and all higher homology groups of
each cyclic group vanish. Products give the assertion for $B\Q^m$.
The fiber of $BN_0\to BN$ is also $B\Q^n$, since taking the fibers
of the maps to $B\sym$ gives the homotopy cartesian square
\[
\begin{array}{ccc}
 BD_n&\longrightarrow&BN_0\\
 \downarrow&&\downarrow\\
 BT_n&\longrightarrow&BN .
\end{array}
\]
The Serre spectral sequence gives the mod-$p$ comparisons.
Finally $D_m$ and $N_0$ are filtered unions of finite groups,
so their positive-degree rational homology vanishes.
\end{proof}

\begin{remark}\label{torsion}
The direction of the first map in \eqref{reliso} matters.
For example, $H_2(BT_1,BD_1;\Z)$ is uniquely divisible by the
mod-$p$ comparisons and has rank one by the rational calculation.
Identify this group with $\Q$ by sending the image of the generator of
$H_2(BT_1;\Z)$ to $1$. With coefficients in $\Q/\Z$ the map from
relative to absolute cohomology in degree two becomes
\[
        \Hom(\Q,\Q/\Z)\longrightarrow\Q/\Z,\qquad
        \lambda\longmapsto\lambda(1).
\]
The map is surjective by injectivity of $\Q/\Z$ as a $\Z$-module.
Rationalizing the absolute group would lose its entire image.
\end{remark}

\begin{proposition}\label{normalizer}
The maps
\begin{align*}
 b^* &: \HH^1(B;\LL)\longrightarrow\HH^1(BN;b^*\LL),\\
 j^* &: \HH^1(B_n;i^*\A)\longrightarrow\HH^1(BN;b^*\A)
\end{align*}
are respectively an isomorphism and a split injection.
\end{proposition}

\begin{proof}
The fibration $BT_n\to BN\to B\sym$ identifies $H^*(BN;\Q)$
with the symmetric polynomials in the $n$ degree-two generators,
since taking invariants under $\sym$ is exact over $\Q$.
The Chern classes pull back to the elementary symmetric polynomials.
Thus $j^*$ is an isomorphism on ordinary rational cohomology, and
$i^*$ is an isomorphism through degree $2n$. These statements
also hold for arbitrary rational vector spaces of coefficients by the
universal coefficient theorem. The first assertion follows from
\eqref{layer} and Lemma~\ref{compare}.

For the second assertion we use the fiberwise form of the
Becker--Gottlieb transfer \cite{BG}. We recall the construction
for local systems, following \cite[Section~4.1]{ABG} and
\cite[Chapter~15]{MS}. The fiber of $j$
is $P=U(n)/N$. The flag manifold $U(n)/T_n$ has $n!$ Schubert
cells, all of even real dimension, and covers $P$ with degree $n!$.
Hence $\chi(P)=1$.

In local systems on $B_n$, let $V=j_!\Sph$, where $j_!$ is
left adjoint to pullback. Its fiber is $\Sigma^\infty_+P$, a finite
spectrum since $P$ is a compact smooth manifold. Thus $V$ is
dualizable \cite[Lemma~4.2]{ABG}, with fiberwise dual $V^\vee$
and dual transport along inverse paths. The diagonal of $P$ gives a natural diagonal of $V$.
Consider the composite
\[
 t:\Sph\xrightarrow{\mathrm{coev}} V\otimes V^\vee
   \xrightarrow{\Delta\otimes 1} V\otimes V\otimes V^\vee
   \xrightarrow{1\otimes\mathrm{ev}} V ,
\]
where the symmetry is included in the evaluation. If
$\epsilon:V\to\Sph$ denotes the augmentation, then $\epsilon t$
is the trace of $\id_V$. On each fiber it has degree $\chi(P)=1$.
Since equivalences of local systems are detected on fibers,
$\epsilon t$ is invertible. Thus $t(\epsilon t)^{-1}$ is a section
of $\epsilon$. This normalization avoids any division by $n!$.
By adjunction, restriction of sections of a system $\M$ on $B_n$
identifies with precomposition by $\epsilon$ on mapping spectra
\[
 \Map_{B_n}(\Sph,\M)\longrightarrow\Map_{B_n}(V,\M).
\]
This gives the splitting with $\M=i^*\A$.
\end{proof}

The linear action of $N_0$ defines a homomorphism to the isotropy
group of $\germ$ at the origin. It is continuous because $N_0$ is
discrete. Its derivative is the given
representation. Proposition~\ref{stable} therefore gives a specified
nullhomotopy $s_0$ of $b^*\delta$ over $BN_0$, using the
tautological identification after adding the trivial rank $n$.
By Proposition~\ref{normalizer} there is a unique class
\begin{equation}\label{omega}
       \omega\in\HH^1(B;\LL),\qquad b^*\omega=o(b,s_0).
\end{equation}
It suffices to prove $\omega=0$. Indeed \eqref{implications} then
gives $b^*[\delta]=0$, and the split injection gives $i^*[\delta]=0$.

\section{Detection on tori}\label{sec:detection}

For $m=n,2n$, let $\mu_m:BT_m\to B$ be induced by the diagonal
representation $(z_1,\ldots,z_m)\mapsto
\operatorname{diag}(z_1,\ldots,z_m,1,\ldots,1)$ of rank $2n$.
For each $m\geq 1$ we give the rings
\[
 S=H^*(B;\Q)=\Q[c_1,\ldots,c_{2n}],\qquad
 R_m=H^*(BT_m;\Q)=\Q[x_1,\ldots,x_m]
\]
the weight grading in which cohomological degree $2a$ has weight
$a$. Then $\mu_m^*c_j=e_j(x_1,\ldots,x_m)$, the elementary symmetric
polynomial, with $e_j=0$ for $j>m$.

\subsection{A comparison for twisted coefficients}

\begin{lemma}\label{LH}
Let $f:BT_m\to B$. Suppose that $u_\alpha\in R_m$ form a finite
family of homogeneous polynomials of weights $a_\alpha$, including
$1$, such that
\begin{equation}\label{ordinary}
 \bigoplus_\alpha H^{r-2a_\alpha}(B;\Q)\longrightarrow H^r(BT_m;\Q),
 \qquad (v_\alpha)\longmapsto\sum_\alpha u_\alpha f^*v_\alpha
\end{equation}
is an isomorphism for $r\le 2n-1$. Then the same formula gives an
isomorphism
\begin{equation}\label{LHmap}
 \bigoplus_\alpha\HH^{1-2a_\alpha}(B;\LL)
 \ \xrightarrow{\ \simeq\ }\ \HH^1(BT_m;f^*\LL).
\end{equation}
In particular $f^*$ is injective in degree one.
\end{lemma}

\begin{proof}
Rational spectra are modules over $\htQ\simeq H\Q$. A class
$u_\alpha$ is represented by a map of constant rational systems
$\Sigma^{-2a_\alpha} H\Q\to H\Q$ over $BT_m$.
Tensoring this map over $H\Q$ with $f^*\M$ defines multiplication by
$u_\alpha$ for any rational system $\M$ on $B$. Pullback and
these multiplications give a natural transformation of exact functors
\[
  \bigoplus_\alpha\Sigma^{-2a_\alpha}\Sec(B;\M)
             \longrightarrow\Sec(BT_m;f^*\M).
\]
On a layer $\Sigma^t HV$ of $\LL$, this induces the ordinary cup-product map on $\pi_k$
\[
 \bigoplus_\alpha H^{t-k-2a_\alpha}(B;V)
            \longrightarrow H^{t-k}(BT_m;V).
\]
Both bases have finite type in each degree, so this map is
\eqref{ordinary} tensored with the rational vector space $V$,
for $r=t-k$. If $k\ge-2$, then $t-k\le d+1=2n-1$.
Apply Lemma~\ref{compare} and take $\pi_{-1}$.
The restriction of \eqref{LHmap} to the summand indexed by $1$
is precisely $f^*$.
\end{proof}

\subsection{The coinvariant algebra}
We record the polynomial calculation over $\Z$ to use it also
modulo two. For any commutative ring $k$, the ring
$k[x_1,\ldots,x_m]$ is free over $k[e_1,\ldots,e_m]$ with basis
\begin{equation}\label{basis}
 \mathcal B_m=
 \left\{x_1^{a_1}\cdots x_m^{a_m}:0\le a_i\le m-i\right\}.
\end{equation}
Indeed start with the monic polynomial
\[
 P(T)=T^m-c_1T^{m-1}+\cdots+(-1)^mc_m
\]
over $k[c_1,\ldots,c_m]$. Adjoin a root $x_1$, then a root $x_2$
of $P(T)/(T-x_1)$, and continue with the successive monic quotients.
Each adjunction is free on the powers of the new root below the degree
of the monic polynomial. The final algebra represents ordered
factorizations $P(T)=\prod_i(T-x_i)$, so it is
$k[x_1,\ldots,x_m]$ with $c_j=e_j$, by comparison of coefficients.
This proves \eqref{basis} in any ordering of the variables.

For $m=n,2n$, $\mu_m$ satisfies Lemma~\ref{LH} with
$\mathcal B_m$, since the $c_j$ with $j>m$ do not enter in the
required degrees. Put
\[
 C_m=R_m/(e_1,\ldots,e_m),
\]
the rational cohomology ring of the complete flag manifold, and write
$C_m[a]$ for its weight-$a$ part. A coordinate restriction sets
the omitted variables to zero and orders the remaining variables by
their indices. It induces a map on these quotients.

\begin{lemma}\label{coin}
For $m\ge n$ and $0\le a\le n-1$, the coordinate restrictions
induce an injection
\[
 C_m[a]\longrightarrow
 \bigoplus_{\substack{I\subset\{1,\ldots,m\}\\ |I|=n}} C_n[a].
\]
\end{lemma}

\begin{proof}
First delete one variable from $C_m$, where $m>n$.
The quotient by this variable is $C_{m-1}$. Each surviving
variable $x$ satisfies $x^{m-1}=0$ there, since it is a root of
$\prod_i(T-x_i)=T^{m-1}$ in $C_{m-1}[T]$, the product being over
the surviving indices. Putting $x$ first in \eqref{basis} shows
that $C_{m-1}$ is free over $\Q[x]/(x^{m-1})$ on homogeneous
generators of nonnegative weights. In particular multiplication by
$x$ is injective on inputs of weight at most $m-3$.

Let $v\in C_m[a]$ vanish under every one-variable deletion, and
assume $a\le m-2$. Inductively write $v=x_1\cdots x_s g$ with
$g$ homogeneous of weight $a-s$, starting at $s=0$.
Set $x_{s+1}=0$ and cancel $x_1,\ldots,x_s$ in $C_{m-1}$.
At each cancellation the input to multiplication has weight at
most $a-1\leq m-3$. Thus the injectivity just proved applies,
including the last deletion from $m=n+1$ to $n$.
The image of $g$ is therefore zero, i.e., $g\in(x_{s+1})$.
At $s=a$ this forces $g=0$. This proves joint injectivity under
one-variable deletions. Iterating down to $C_n$ gives the claim.
\end{proof}

The weight bound in Lemma~\ref{coin} is sharp. In $C_{n+1}$ the element $x_1^n$ is nonzero by
\eqref{basis}, and every restriction to $C_n$ kills it.

\begin{proposition}\label{joint}
For $I\subset\{1,\ldots,2n\}$ with $|I|=n$, let
$a_I:T_n\to T_{2n}$ be the coordinate inclusion. The maps
\[
 (Ba_I)^*:\HH^1(BT_{2n};\mu_{2n}^*\LL)
              \longrightarrow\HH^1(BT_n;\mu_n^*\LL)
\]
are jointly injective. Here we identify $\mu_n$ with
$\mu_{2n}Ba_I$ by the permutation $P_I$ sending the first block
of $n$ coordinates to $I$ and the second to $I^c$, each in
increasing order.
\end{proposition}

\begin{proof}
In the decomposition \eqref{LHmap} for $\mu_m$, filter the direct
sum by allowing basis elements of weight at most $a$.
Only $a\le n-1$ occur. Indeed the coefficient of a basis element
of weight $a$ belongs to $\pi_{2a-1}\Sec(B;\LL)$, which vanishes
for $2a-1>d-1$ by \eqref{layer} and the finite Postnikov filtration.

Restriction preserves this filtration. To see this, expand the
restriction of $u\in\mathcal B_{2n}$ of weight $a$ uniquely as
\[
           (Ba_I)^*u=\sum_{v\in\mathcal B_n} v\,\mu_n^*P_v ,
\]
where $P_v\in\Q[c_1,\ldots,c_n]$ has weight $a-\wt(v)$ whenever
nonzero. For a coefficient $z$ from $B$, inverse transport along the homotopy
$\mu_n\simeq\mu_{2n}Ba_I$ induced by $P_I$
identifies the restriction of $\mu_{2n}^*z$ with $\mu_n^*z$.
The projection formula gives
\[
         (Ba_I)^*(u\,\mu_{2n}^*z)
                         =\sum_v v\,\mu_n^*(P_v z).
\]
Only the constant $P_v$ contribute to the weight-$a$ quotient.
Consequently on that quotient the simultaneous restriction map is
\[
 \left(C_{2n}[a]\longrightarrow\bigoplus_I C_n[a]\right)
                \otimes_\Q\id_{\HH^{1-2a}(B;\LL)} .
\]
It is injective by Lemma~\ref{coin}. The filtration is finite, so
the simultaneous restriction map itself is injective.
\end{proof}

\subsection{A second detecting map}
The geometry below requires an integral matrix $W$ all of whose
maximal minors are nonzero. We also need detection on the torus
defined by $W$. A single explicit matrix has both properties.

\begin{lemma}\label{weights}
Set
\[
 W=\begin{pmatrix} I_n\\ 2C\end{pmatrix},\qquad
 C_{ij}=\frac{(2n)!}{i+j}\quad(1\le i,j\le n).
\]
Every $n$ rows of $W$ are independent. For the associated
homomorphism $W:T_n\to T_{2n}$ the map $f_W=\mu_{2n}BW$ induces
an injection
\[
          f_W^*:\HH^1(B;\LL)\longrightarrow\HH^1(BT_n;f_W^*\LL).
\]
\end{lemma}

\begin{proof}
All entries are integral. Each maximal minor reduces, up to sign and
a power of $2$, to a square minor of $C$. A dependence among the
columns of an $s$-by-$s$ submatrix of $C$ would give a rational
function $\sum_{j\in J}b_j/(x+j)$, $|J|=s$, vanishing at $s$
distinct positive integers. Its numerator after clearing denominators
has degree at most $s-1$, so it vanishes identically, forcing every
$b_j=0$.

Write the rows of $W$ as integral linear forms $w_i$ in the Chern
roots $x_1,\ldots,x_n$. Then
$f_W^*c_j=e_j(w_1,\ldots,w_{2n})$. In each degree through $2n-1$
form the integral matrix of \eqref{ordinary} with $\mathcal B_n$
and the monomial bases for the other factors. Modulo two the weights
are $x_1,\ldots,x_n,0,\ldots,0$. The reduced matrix is therefore
the one for $\mu_n$, which is invertible over $\F_2$ by
\eqref{basis}. Thus the original matrix is square with odd determinant
and is invertible over $\Q$. Apply Lemma~\ref{LH}.
\end{proof}

\section{Transverse holomorphic germs}\label{sec:geometry}

We construct a nullhomotopy on $BD_{2n}$ whose restrictions can be
computed in two ways. Write $s_{\mathrm{lin}}$ for the restriction
of $s_0$ along $BD_n\to BN_0$. It is the nullhomotopy for the
linear germs of the coordinate action on $\C^n$.

\begin{proposition}\label{compat}
There are homotopy classes of nullhomotopies
\[
 s_{\mathrm{amb}}\ \text{of }\ \mu_{2n}^*\delta|_{BD_{2n}},
 \qquad
 s_W\ \text{of }\ f_W^*\delta\ \text{on }BT_n
\]
with the following properties on $BD_n$.
\begin{enumerate}
\item $(BW)^*s_{\mathrm{amb}}=s_W|_{BD_n}$.
\item $(Ba_I)^*s_{\mathrm{amb}}=s_{\mathrm{lin}}$ for every
$|I|=n$, using the identification $P_I$ of
Proposition~\ref{joint}.
\end{enumerate}
In both statements $W$ and $a_I$ also denote the homomorphisms
on the torsion subgroups with the discrete topology.
\end{proposition}

\subsection{A foliation on a coordinate open set}
Let
\[
 U=\{z\in\C^{2n}: \text{at least $n$ coordinates of $z$ are nonzero}\}.
\]
The complement is a finite union of complex coordinate subspaces of
codimension $n+1$. Thus $U$ is $2n$-connected. Indeed a smooth
sphere of dimension at most $2n$ in $U$ bounds a map of a disk
in $\C^{2n}$. A smooth extension can be made transverse to the
finitely many subspaces relative to a collar of the boundary.
The disk has dimension at most $2n+1<2(n+1)$, so the resulting
extension misses every one of them. Smooth approximation suffices
for arbitrary continuous spheres.

Let $H=(\C^\times)^n$ act diagonally on $U$ by the characters
with exponents the rows of $W$ in Lemma~\ref{weights}. The
infinitesimal action at $z$ is
\begin{equation}\label{orbit}
 \lambda_z:\C^n\longrightarrow\C^{2n},\qquad
 a\longmapsto (z_i w_i(a))_{i=1}^{2n}.
\end{equation}
It is injective by the condition on the maximal minors. Its image
$L_z$ defines a regular holomorphic foliation of complex codimension
$n$. In fact, choose an index set $J$ of $n$ nonzero coordinates
at $z$, and choose local logarithms of those coordinates. Denote
the submatrix of rows in $J$ by $W_J$. The transverse map is
\begin{equation}\label{box}
 h_J(z)=z_{J^c}\cdot\exp\big(-W_{J^c}W_J^{-1}\log z_J\big),
\end{equation}
with componentwise operations. The pair $(\log z_J,h_J(z))$ is
a holomorphic coordinate system. Small $H$-translations vary only
the first block. In particular the construction is local along
plaques and allows finite stabilizers.

Fix a countable, locally finite cover $(U_\alpha)$ by such product
charts with transverse maps $h_\alpha$. Include for each $J$
a chart centered at the point with $z_J=1$ and $z_{J^c}=0$,
using logarithms vanishing at $1$. We may add these finitely many
charts to a locally finite cover.

\subsection{A common model for the homotopy quotients}
The groups $K$ we use are $T_n$ acting by $W$, the discrete
group $D_{2n}$ acting by all diagonal roots of unity, and $D_n$
acting either by $W$ or by a coordinate inclusion. Write
$\rho_K:K\to U(2n)$ for the corresponding representation and
$g_K=B\rho_K:BK\to B$, with the inclusion into $\GL(2n,\C)$
understood. All these actions preserve the foliation.

We describe the cover in the model for the homotopy quotient in order
to keep track of the homotopies of classifying maps. Let $\G_K$
have objects $(\alpha,z)$ for $z\in U_\alpha$ and arrows
\[
    (\alpha,z)\xrightarrow{k}(\beta,kz),
        \qquad z\in U_\alpha,\quad kz\in U_\beta,\quad k\in K .
\]
For fixed labels the arrow space has the subspace topology from
$K\times U$, and composition is multiplication in $K$. In
particular the arrow includes $k$ even at a point with stabilizer.
Let $Z_K$ be the fat realization of its nerve, so that only face
identifications are imposed. Forgetting the labels and then the
point of $U$ gives $q_K:Z_K\to BK$.

\begin{lemma}\label{quotient}
The map $q_K$ is naturally equivalent over $BK$ to the bar projection
$EK\times_K U\to BK$. In particular its homotopy fiber is $U$. For a homomorphism compatible with the actions on $U$, the induced
map on the models $Z_K$ applies the homomorphism to the arrow labels.
\end{lemma}

\begin{proof}
Forget the labels to obtain a map to the fat realization of the action
groupoid $K\ltimes U$. We give a homotopy inverse. Choose a partition
of unity $(r_\alpha)$ with $\operatorname{supp}(r_\alpha)\subset U_\alpha$
and fix an ordering of the cover. In a simplex given by a string of
arrows with barycentric coordinates $t_i$, replace the vertex $z_i$
by the ordered block of vertices $(\alpha,z_i)$ with weights
$t_i r_\alpha(z_i)$. Omit vertices of weight zero. Join consecutive
copies by arrows labelled by the identity of $K$ and retain the
original group elements between blocks.

This rule respects faces, since deleting an entire block composes
the adjoining arrows. Near each vertex $z_i$ only finitely many
supports occur. Shrinking the neighborhood, we may discard all
supports missing $z_i$ and arrange that the neighborhood lies in
every remaining $U_\alpha$. In this fixed finite list we allow
zero weights. The formula is continuous there and deleting the
zero weights is exactly a face identification. For the composite on the labelled realization,
start each block with the original labelled vertex of weight
$(1-s)t_i$ and give its copies the weights $s t_i r_\alpha(z_i)$.
This is a homotopy from the identity to the composite. The same
formula without the labels treats the other composite.

For $K\ltimes U$ the nerve in degree $r$ is $K^r\times U$.
Degeneracies insert the identity of a Lie group or a discrete group
and are closed cofibrations. Hence the projection from fat to ordinary
realization is an equivalence \cite[Proposition~A.1(iv)]{Segal74}. The
ordinary realization is the two-sided bar model for $EK\times_K U$
over $BK$. Its projection has homotopy fiber $U$ by
\cite[Theorem~7.6]{May}, since $K$ is a well-pointed topological
group. All the forgetful maps are natural in the action. The repeated
vertices in the above homotopies are degenerate after projection to
the ordinary realization $BK$.
\end{proof}

\subsection{Germs and the normal identification}
For every arrow as above there is a unique biholomorphic germ
$\theta$ at $h_\alpha(z)$ satisfying
\begin{equation}\label{germ}
                   h_\beta\circ k=\theta\circ h_\alpha
                     \quad\text{near }z .
\end{equation}
Indeed $k$ commutes with the $H$-action and preserves the orbit
distribution. In product charts
$h_\beta k$ is locally independent of the first block. The inverse
germ is obtained using $k^{-1}$. Uniqueness gives compatibility
with composition.

The arrow map is continuous in the sheaf topology. With $k$ fixed,
one holomorphic representative works as $z$ varies in a sufficiently
small neighborhood. This suffices when $K$ is discrete. For
$K=T_n$, write $k'k^{-1}=\exp a$ for $k'$ near $k$ and $a$
small in the Lie algebra of $T_n$. Shrink the neighborhood of $z$
so that the paths $\exp(ta)k y$, $0\le t\le1$, remain in the target
chart for all $y$ in it and all such $a$. These paths are tangent
to the foliation. Hence $h_\beta k'=h_\beta k$ there. This proves
continuity for the acting torus. For the full group of diagonal roots
of unity we have used the discrete topology throughout.

Thus $(\alpha,z)\mapsto h_\alpha(z)$ and \eqref{germ} define a
continuous functor $\G_K\to\germ$, giving a map
$h_K:Z_K\to E$. We first project to the ordinary realization of
the nerve of $\G_K$ and then apply the realized functor.

We verify the classifying property of $E$. Put $\Gamma=\germ$
and $T=\|N_\bullet\Gamma\|$. The identity germs form an open
and closed set by the sheaf topology and the identity theorem
on connected balls. Each degeneracy thus embeds onto an open and
closed subspace and is a closed cofibration. Hence the projection
$q:T\to E$ is a homotopy equivalence by
\cite[Proposition~A.1(iv)]{Segal74}.

A Haefliger cocycle \cite{Haefliger} on a CW complex $X$ gives
a map $X\to T$ by ordering the charts and weighting the string of
transition germs by a locally finite subordinate partition of unity.
Two choices for the same structure give homotopic maps by joining
the two strings with the change of charts and scaling their weights
by $1-s$ and $s$. Applying this construction on $X\times[0,1]$
gives invariance under concordance.

Conversely, we construct a cocycle on $T$ by barycentric subdivision.
In an $r$-simplex $(\gamma_\bullet,t)$, let $u_S$ be the subdivision
coordinate at the barycenter of the face indexed by
$\varnothing\ne S\subseteq\{0,\ldots,r\}$. Put
\[
                  w_j=\sum_{|S|=j+1}u_S,\qquad V_j=\{w_j>0\}.
\]
The faces with $u_S>0$ form a chain under inclusion. At a point of
$V_j$, each representative simplex thus has a unique such face
$S_j$ of dimension $j$. Select its last vertex $i_j=\max S_j$.
The indices are locally constant where defined in each simplex.
Face inclusions preserve these choices, and deleting an interior
vertex composes the adjacent arrows.
Hence the selected objects and the intervening composites, with
their inverses, give a continuous cocycle on the cover $(V_j)$ of $T$.
Since the original weights satisfy
\[
              t_i=\sum_{S\ni i}\frac{u_S}{|S|},\qquad
              t_{i_j}\geq\frac{w_j}{j+1}>0\quad\text{on }V_j,
\]
each selected vertex locally picks out a chart of the original
cocycle upon pullback to $X$. This recovers that cocycle up to
refinement.

For the other composite, put
\[
 m=\max_j w_j,\qquad R=\sum_j(w_j-m/2)_+,\qquad
 r_j=\frac{(w_j-m/2)_+}{R}.
\]
Both $m$ and $R$ are continuous, since their formulas agree on
faces, and $R\ge m/2>0$. Fix $y_0\in T$ and let
$J=\{j:w_j(y_0)>0\}$. This set is finite and its weights sum to
one at $y_0$. Thus $\sum_{j\in J}w_j>1-m/2$ on a neighborhood of
$y_0$, where consequently $r_j=0$ for all $j\notin J$. Since
$\operatorname{supp}(r_j)\subseteq\{w_j\ge m/2\}\subseteq V_j$,
the $r_j$ form a locally finite subordinate partition of unity.

Use this partition in increasing order of $j$ to obtain $c:T\to T$.
The indices $i_j$ are nondecreasing. Repetitions of an index are
joined by identity arrows and hence merge under $q$. Thus $qc$ is
represented in the original simplex by the weights
\[
                 b_i=\frac{1}{R}\sum_{\max S=i}(u_S-m/2)_+ .
\]
These weights vary continuously, respect face inclusions and vanish
whenever $t_i=0$. It follows that
\[
 H_s([\gamma_\bullet,t])=[\gamma_\bullet,(1-s)b+st]\in E
\]
defines a homotopy from $qc$ to $q$. Since $q$ is a homotopy
equivalence, $c\simeq\id_T$. For any $f:X\to T$ the pullback
cocycle therefore has classifying map $cf\simeq f$. This proves
the classification up to concordance.

Let $G=\GL(n,\C)$ and let $D:\Gamma\to G$ be the differentiation
functor. On fat realizations $\|N_\bullet D\|$ preserves the
subdivision weights and the selected vertex indices, even when a
nonidentity germ has identity derivative. By the chain rule the
selected linear transitions are precisely the derivatives of the
selected transition germs. Writing $q_\Gamma=q$ and $q_G$ for the
corresponding projections to ordinary realizations, we have
\[
          |N_\bullet D|\circ q_\Gamma=q_G\circ\|N_\bullet D\|.
\]
Thus $p=|N_\bullet D|$ classifies the normal bundle.

We need a specific homotopy $\bar p h_K\simeq g_Kq_K$.
The derivative of \eqref{germ} identifies the normal bundle of the
germ cocycle with the quotient in the $K$-equivariant sequence
\[
 0\longrightarrow U\times\C^n
 \xrightarrow{\lambda} U\times\C^{2n}\longrightarrow
 TU/L\longrightarrow0 ,
\]
where $\lambda$ is given by \eqref{orbit}. The $K$-action on the $\C^n$ factor in the first term
is trivial since $K$ commutes with $H$. Use the orthogonal splitting
for the standard Hermitian metric, preserved by every $\rho_K$.
In transverse coordinates the isomorphism from the normal bundle
plus $\C^n$ to the middle bundle has matrix
\begin{equation}\label{matrix}
 A_\alpha(z)(v,a)
       =\big(dh_\alpha(z)|_{L_z^\perp}\big)^{-1}v+\lambda_z(a).
\end{equation}
For each arrow of $\G_K$ the two summands satisfy
\begin{equation}\label{naturality}
 A_\beta(kz)\big(d\theta_{h_\alpha(z)}\oplus I_n\big)
                      =\rho_K(k) A_\alpha(z).
\end{equation}
Indeed, $\rho_K(k)$ maps $L_z^\perp$ onto $L_{kz}^\perp$.
Differentiating \eqref{germ} on $L_z^\perp$ gives
\[
 dh_\beta(kz)|_{L_{kz}^\perp}\circ\rho_K(k)|_{L_z^\perp}
       =d\theta_{h_\alpha(z)}\circ dh_\alpha(z)|_{L_z^\perp}.
\]
This proves \eqref{naturality} on the first summand. On the second
it follows from $\rho_K(k)\lambda_z=\lambda_{kz}$. Hence the
matrices $A_\alpha(z)$ define a natural isomorphism of the two
functors to $\GL(2n,\C)$.
Realize the natural isomorphism on ordinary nerves
\cite[Proposition~2.1]{Segal68} and precompose the resulting homotopy
with the projection from $Z_K$. Both \eqref{germ} and \eqref{matrix}
are preserved by restriction of the action. The maps $h_K$ together
with these homotopies are therefore compatible lifts in the sense
of Proposition~\ref{stable}.

\subsection{Descent and the two comparisons}

\begin{lemma}\label{descent}
Pullback by $q_K$ gives a bijection between homotopy classes of
nullhomotopies of $g_K^*\delta$ on $BK$ and those of
$q_K^*g_K^*\delta$ on $Z_K$.
\end{lemma}

\begin{proof}
By Lemma~\ref{quotient} the homotopy fiber of $q_K$ is $U$,
which is $2n$-connected. Thus pullback is an isomorphism on ordinary
cohomology with constant coefficients through degree $2n$, by the
Serre spectral sequence. Equation~\eqref{layer} and
Lemma~\ref{compare} show that it induces isomorphisms on $\HH^1$
and $\HH^0$ with coefficients in $g_K^*\A$.
The isomorphism on $\HH^1$ detects the existence of a nullhomotopy.
When one exists, $\HH^0$ acts simply transitively on the set of homotopy classes
of nullhomotopies, by concatenating with loops at the zero cocycle.
Pullback respects these actions.
\end{proof}

\begin{proof}[Proof of Proposition~\ref{compat}]
Apply Proposition~\ref{stable} to $(h_K,A_\alpha)$ over $Z_K$,
and then Lemma~\ref{descent}. For $K=D_{2n}$ we obtain
$s_{\mathrm{amb}}$, and for $K=T_n$ we obtain $s_W$.

The restrictions of these two actions to $D_n$ by $W:D_n\to D_{2n}$
and by $D_n\to T_n$, respectively, give the same action on $U$.
On $Z_{D_n}$ the two restricted functors and the matrices
\eqref{matrix} agree. The bijection in Lemma~\ref{descent} is natural for the action
homomorphisms, since it is induced by pullback. This proves (i).

For (ii), let $J=I^c$ and choose $z^0_I=0,\ z^0_J=1$
componentwise. This point lies in $U$ and is fixed by $a_I(D_n)$.
In the chosen chart at $z^0$, the fixed object gives a functor from
the one-object group $D_n$ to $\G_{D_n}$ for the coordinate
action. Its fat realization followed by $q_{D_n}$ is the canonical
equivalence from the fat realization of $D_n$ to $BD_n$.
Pullback along this equivalence is bijective on homotopy classes
of nullhomotopies. We may therefore compute the descended class
on this object.

On the slice $z_J=1$, \eqref{box} is just $z_I$. Thus
\eqref{germ} is precisely the diagonal linear germ at the origin on
the $I$-coordinates. At $z^0$ the tangent space to the
$H$-orbit is $L_{z^0}=\C^J$ and $dh_J|_{\C^I}$ is the coordinate
identification. Formula~\eqref{matrix} becomes
\[
                    A_\alpha(z^0)=P_I(I_n\oplus W_J).
\]
A path from $W_J$ to $I_n$ in $\GL(n,\C)$ is equivariant
on the second summand because its $D_n$-action is trivial.
It gives a path of natural isomorphisms from this matrix to $P_I$.
Upon realization this path deforms the comparison homotopy,
with both endpoints fixed, to the one induced by $P_I$ on $BD_n$.
The latter extends over $BT_n$. Hence the two prescribed
nullhomotopies agree in (ii).
\end{proof}

\section{Proof of Theorem \texorpdfstring{\ref{lift}}{B}}\label{sec:finish}

\begin{proof}
For $n=1,2$ we have $2n-2\le n$, and \eqref{land} suffices by
cellular obstruction theory. Let $n\ge3$, and let $\omega$ be the
class in \eqref{omega}. Define the second class using the pair
$(BT_{2n},BD_{2n})$ by
\[
              \eta=o(\mu_{2n},s_{\mathrm{amb}})
                       \in\HH^1(BT_{2n};\mu_{2n}^*\LL).
\]
Restriction of \eqref{omega} along the map of pairs
$(BT_n,BD_n)\to(BN,BN_0)$ gives
$\mu_n^*\omega=o(\mu_n,s_{\mathrm{lin}})$.
For every coordinate inclusion $a_I$, Proposition~\ref{compat}\,(ii)
and naturality of \eqref{reliso} now give
\[
        (Ba_I)^*\eta=o(\mu_n,s_{\mathrm{lin}})
                    =\mu_n^*\omega=(Ba_I)^*\mu_{2n}^*\omega .
\]
Here we use inverse transport along the homotopy
$\mu_n\simeq\mu_{2n}Ba_I$ defined by $P_I$ both on $BT_n$ and on
$BD_n$. Thus the comparison uses the prescribed boundary path
as well as the underlying coefficient system. Proposition~\ref{joint} gives
$\eta=\mu_{2n}^*\omega$.

Restrict this identity along $W$ on the pair $(BT_n,BD_n)$.
By Proposition~\ref{compat}\,(i) and \eqref{implications},
\[
     f_W^*\omega=(BW)^*\eta
                 =o(f_W,s_W|_{BD_n})=0 ,
\]
since $s_W$ exists over $BT_n$. Lemma~\ref{weights} implies
$\omega=0$. It follows from \eqref{omega} and \eqref{implications}
that $b^*[\delta]=0$ with the original coefficients. The transfer
in Proposition~\ref{normalizer} gives $i^*[\delta]=0$.
Proposition~\ref{stable} supplies the lift.
\end{proof}

\section*{AI Assistance Disclosure}

The AI tool ChatGPT (OpenAI) was used in the preparation of this manuscript. The authors have independently verified all
AI-assisted content and take full responsibility for the final manuscript.

\end{document}